\documentclass[11pt, oneside]{article}   	
\usepackage{graphicx}				
\usepackage{amssymb}
\usepackage{amsthm}
\usepackage{amsmath}
\usepackage{comment}
\usepackage{xcolor}

\newcommand\innerproduct[2]{\langle #1,#2\rangle}

\newcommand\ar{\mathbb{R}}
\newcommand\Ren[1]{\mathbb{R}^{#1}}

\newcommand\vsphere{\mathbb{S}^V}
\newcommand\sphere[1]{\mathbb{S}^{#1}}
\newcommand\norma[1]{|\!| #1 |\!|}
\newcommand\sgn[1]{\text{sgn}(#1)}
\newcommand\normap[1]{\norma{#1}_p}
\newcommand\normaq[1]{\norma{#1}_q}
\newcommand\normatwo[1]{\norma{#1}_2}
\newtheorem{theorem}{Theorem}

\newtheorem{lemma}{Lemma}

\title{Second-order differences of support functions of zonoids and subspaces of $\ell_p^n$ }

\author{Yossi Lonke\thanks{%
Faculty of Science and Technology,
Beijing Normal-Hong Kong Baptist University,
Zhuhai, Guangdong, China.
\newline
Email: \texttt{josephlonke@bnbu.edu.cn}}}

\date{}							

\begin{document}
  \maketitle
  \begin{abstract}
  It is proved that the average of a second-order difference of support functions of zonoids
  along certain $1$-Lipschitz antipodal paths has a quadratic lower bound. As an application, 
  we prove that  if $1\leq p<2$ then no finite dimensional central section of the unit ball of $\ell_p^n$  whose dimension is at least $3$ is a zonoid.
   \end{abstract}

\medskip

\section*{Introduction}

The simplest convex sets in $\Ren{n}$ are intervals. A Minkowski sum of a finite number of intervals is called a \emph{zonotope}.
A limit of zonotopes in the Hausdorff metric is called a \emph{zonoid}.  Zonotopes are centrally symmetric with respect
to the sum of mid-points of the intervals, hence so are zonoids. In the two-dimensional plane every centrally symmetric convex
polygon is a zonotope. Since centrally symmetric convex polygons are dense in the set of centrally symmetric convex and compact sets in the plane, it follows
that every centrally symmetric compact and convex subset of $\Ren{2}$ is a zonoid. 

\medskip

Since support functions are additive with respect to Minkowski sums, the support function of a zonotope $Z=\sum_{i=1}^m[-u_i,u_i]$ in $\Ren{n}$
is
\begin{equation}\label{zonotopeSupportFunction}
h_Z(x)=|\innerproduct{x}{u_1}|+\cdots + |\innerproduct{x}{u_m}|.
\end{equation}
It follows that if $Z$ is full dimensional then the dual space of $(\Ren{n},Z)$ is isometrically isomorphic to a subspace of $\ell_1^m$, hence $(\Ren{n},Z)$ itself is isometrically isomorphic to a quotient
of $\ell_{\infty}^m$, and $Z$ is a metric projection of an $m$-dimensional cube.

\medskip

It follows from (\ref{zonotopeSupportFunction}) that $h_Z(x)$ has an integral representation of the form
\begin{equation}\label{integralRepresentation}
h_Z(x)=\int_{\sphere{n-1}}|\innerproduct{x}{u}|\,d\mu(u),
\end{equation}
where $\mu$ is a symmetric discrete measure concentrated at  the points $\pm u_i/\normatwo{u_i}$,  assigning mass $\normatwo{u_i}/2$ to
each one of them.  A compactness argument
yields an integral representation of the form (\ref{integralRepresentation})  of support functions of zonoids, which was already known to Lévy \cite{Levy}, in an equivalent form.

\medskip

In general it is rather difficult to determine whether a concrete convex body is a zonoid or not. The dual  problem is to 
decide whether a concrete norm can be realized as a norm of a subspace of $L_1$. The question whether
$\ell_q^n$ with $q>2$ and $n\geq 3$ is an  $L_1$-subspace had been open for a long time. Rosenthal, in an unpublished work, and later Witsenhausen \cite{Witsen} obtained
partial results, showing that if $q$ is sufficiently far from $2$ then the answer is negative. Bolker \cite{Bolker} conjectured that the answer is negative for all $q>2$, and finally  Dor \cite{Dor} proved that if $q>2$ then
$\ell_q^3$ is not an $L_1$-subspace. Some decades later, Koldobsky and the author formulated a \emph{second derivative test}, which, if applicable,
establishes the fact that the corresponding normed space is not isometrically isomorphic
to a subspace of $L_p$, where $0<p\leq 2$.  The $\ell_q^3$ norm passed the second derivative test, thus providing an alternative proof of Dor's result. 

\medskip

In what follows, we employ standard notation. In particular, $B_p^m$ denotes the unit ball of $\ell_p^m$. Euclidean norms are denoted by $|\cdot |$.
If $K$ is a convex body in a Euclidean space, then $K^{\circ}$ is its polar with respect to the inner product.  We consider only centrally
symmetric convex bodies, centered at the origin of their ambient space. In particular, the term \emph{zonoid} refers to a zonoid centered at the origin. We say
that a normed space isometrically isomorphic to a subspace of $L_1[0,1]$ is an $L_1$-subspace.

\section*{Main result}
Let $1<p<2$. Consider a $3$-dimensional subspace $E\subset \ell_p^4$. 
\begin{equation}\label{theQuestion}
\hbox{\bf Is $E\cap B_p^4$ a zonoid?}
\end{equation}
 The dual is
a quotient of $\ell_q^4$, where $q=p/(p-1)$. The dual norm is given by the formula
\[ \norma{x}=\inf\{\normaq{x-v}: v\in E^{\perp}\}.\]
Since $E^{\perp}$ is one dimensional, there is some nonzero vector $v\in\ell_q^4$ such that
\begin{equation}\label{quotientNorm}
\norma{x}=\inf\{\normaq{x-tv}: t\in\ar\}=\inf_{t\in\ar}\Big(\sum_{i=1}^4|x_i-tv_i|^q\Big)^{1/q}.
\end{equation}
If  at least one of  the coordinates of $v$ is zero, then it is not hard
to see that the quotient $\ell_q^4/[v]$ is a $q$-sum of the form $\ar\oplus_q Y$, where $Y$ is a two-dimensional quotient space of $\ell_q^3$.
By (\cite{KoldLonke}, Theorem 3) , such spaces are not $L_1$ subspaces. 

\medskip

The second derivative test requires the existence of a two-dimensional subspace $F$, and a fixed transverse direction $w$,
such that at every nonzero point of $F$, the second derivative in the $w$-direction vanishes.  It can be shown that even in the case of a three-dimensional
quotient $\ell_q^4/[v]$ where $2<q<\infty$ and all four coordinates of $v$ are nonzero, this condition cannot be satisfied\footnote{The details of the proof will be given elsewhere. }. Such quotient spaces are not
only generic, they also appear in concrete, familiar situtations.

\medskip
Recall that for a natural number $n$  the $n$-th Rademacher function is defined by
\[ r_n(t)={\rm sign}\sin(2^n\pi t),\qquad (0\leq t\leq 1).\]
Fix $1<p<2$. Consider the three-dimensional space $X$ spanned by $r_1,r_2,r_3$ inside $L_p[0,1]$. Let $w_1,w_2,w_3$ denote the columns of the matrix 
\[
\begin{pmatrix}
1 & -1 & -1 \\
1 & -1 & 1 \\
1 & 1 & -1 \\
1 & 1 & 1 \\
\end{pmatrix}
\]
Put $u_i=4^{-1/p}w_i$. 
Send $r_i$ to $u_i$ and extend linearly. A straightforward calculation shows that the resulting map is an isometric isomorphism from $X$ onto span$\{u_1,u_2,u_3\}$ inside $\ell_p^4$.
With $q=p/(p-1)$, the dual space $X^*$ is isometrically isomorphic to the quotient $\ell_q^4/[v]$, where $[v]$ is a $1$-dimensional subspace of $\ell_q^4$ spanned by a a vector
orthogonal to span$\{u_1,u_2,u_3\}$. Such a vector is $(1,-1,-1,1)$, all of whose coordinates are nonzero. It is for such quotient spaces that we require a new method.

Instead of the second derivative of the norm along an entire two-dimensional subspace, we consider 
the second-order difference of a support function $h$ defined on $\mathbb{R}^m$,
\[ D_th(v;w)=h(v+tw)+h(v-tw)-2h(v),\qquad (t\in\mathbb{R}, v,w\in\mathbb{R}^m),\]
and instead of a whole two-dimensional subspace, we confine the analysis to a $1$-Lipschitz antipodal path,  lying on the boundary
of the dual unit ball. The result is

\begin{theorem}
Let $Z$ be a $d$-dimensional zonoid in a $d$-dimensional inner product space $V$, with a support function $h$.
Let $\gamma:[0,L]\to V$ be
a $1$-Lipschitz path, such that $\gamma(0)=-\gamma(L)$. Then for every  $w\in V\backslash\{0\}$ and every $0<t\leq \frac{L}{2|w|}$,
\[ \int_0^LD_th(\gamma(s); w)\,ds\geq t^2\frac{h(w)^2}{\mu(\vsphere)},\]
where $\vsphere$ denotes the unit sphere of $V$, and $\mu$ is the generating measure of~$h$.
\end{theorem}
For the proof, we need a lemma.
\begin{lemma}
Let $f:[0,L]\to\mathbb{R}$ be a $1$-Lipschitz function satisfying ${f(0)f(L)\leq 0}$. If $0\leq a\leq L/2$, then
\begin{equation}\label{crossingLemma}
\int_0^L (a-|f(s)|)_+\,ds\geq\frac{1}{2}a^2.
\end{equation}
\end{lemma}
\begin{proof}
The inequality trivially holds if $a=0$. Assume $a>0$. Pick $s_0\in [0,L]$ such that $f(s_0)=0$.  

\noindent One of the intervals $[s_0,s_0+a]$, $[s_0-a,s_0]$ is contained in $[0,L]$.
If it is the first one,  then,  since by the Lipschitz condition $|f(s)|\leq |s-s_0|$ for every $s\in [0,L]$,

\[ \int_0^L(a-|f(s)|)_+\,ds\geq \int_{s_0}^{s_0+a}(a-(s-s_0))\,ds=\frac{1}{2}a^2. \]
Similarly, if it is the second one, then 
\[ \int_0^L(a-|f(s)|)_+\,ds \geq \int_{s_0-a}^{s_0}(a-(s_0-s))\,ds=\frac{1}{2}a^2.\]
\end{proof}
\subsubsection*{Proof of Theorem 1}
From the elementary identity
\[ |a+b|+|a-b|-2|a|=2(|b|-|a|)_+, \qquad (a,b\in\ar),\]
and the integral representation (\ref{integralRepresentation}) applied to the Euclidean structure of $V$, 
\[ 
\begin{aligned}
D_th(v;w)&=\int_{\vsphere}|\innerproduct{v+tw}{\theta}|+|\innerproduct{v-tw}{\theta}|-2|\innerproduct{v}{\theta}|\,d\mu(\theta)\\
&=2\int_{\vsphere}(|\innerproduct{tw}{\theta}|-|\innerproduct{v}{\theta}|)_+\,d\mu(\theta).
\end{aligned}
\]

Hence, for every $s\in [0,L]$,

\[ D_th(\gamma(s);w)=2\int_{\vsphere}(|t\innerproduct{w}{\theta}|-|\innerproduct{\gamma(s)}{\theta}|)_+\,d\mu(\theta).\]
By Tonelli's theorem,
\begin{equation}\label{equality}
\int_0^L D_th(\gamma(s);w)\,ds=2\int_{\vsphere}\int_0^L(|t\innerproduct{w}{\theta}|-|\innerproduct{\gamma(s)}{\theta}|)_+\,ds\,d\mu(\theta).
\end{equation}
Fix $\theta\in\vsphere$, and assume  that $0<t\leq\frac{L}{2|w|}$. Then $|t\innerproduct{w}{\theta}|\leq L/2$, and
the function $f(s)=\innerproduct{\gamma(s)}{\theta}$ is $1$-Lipschitz, because
\[ |f(s_1)-f(s_2)|\leq |\innerproduct{\gamma(s_1)-\gamma(s_2)}{\theta}|\leq |\gamma(s_1)-\gamma(s_2)|\leq |s_1-s_2|.\]
Moreover, $f(0)f(L)\leq 0$.
By Lemma 1, the right hand side of  (\ref{equality}) is bounded below by
\[ t^2\int_{\vsphere}|\innerproduct{w}{\theta}|^2\,d\mu(\theta), \]
and an application of the Cauchy-Schwarz inequality yields the desired inequality.

\section*{}

\bigskip

\section*{Sections of $\ell_p$ with $1\leq p<2$.}
Assume $1<p<2$ and $q=p/(p-1)$.
If $\normap{x}=1$, then the gradient of the $p$-norm evaluated at $x$, namely,
\[ \Phi_p(x)=(\sgn{x_1}|x_1|^{p-1},\dots, \sgn{x_m}|x_m|^{p-1}) ,\]
satisfies $\normaq{\Phi_p(x)}=1$ and  $\innerproduct{\Phi_p(x)}{x}=1$ and $ |\innerproduct{\Phi_p(x)}{y}|\leq \normap{y}$ for every~$y$. Thus
$\Phi_p(x)$ is a  norming functional at the point $x$.

\begin{lemma}
Let $1<p<2$, let $E\subset\mathbb{R}^m$ be a linear subspace,
and let $K=B_p^m\cap E$. For every $x\in\partial K$, the vector
\[
U(x)=P_E(\Phi_p(x))
\]
belongs to $\partial K^\circ$, where $P_E$ denotes the
orthogonal projection onto $E$.
Moreover, if $x_j=0$ for some $1\le j\le m$, then, setting
$w=P_Ee_j$ and $q=p/(p-1)$,
\begin{equation}\label{mainInequality}
0\le D_t h_K(U(x);w)\le\frac{2}{q}|t|^q
\qquad(t\in\mathbb{R}).
\end{equation}
\end{lemma}
\begin{proof}
The left hand side of inequality (\ref{mainInequality}) follows from the convexity of $h_K$.
For every $y\in E$, by H\"older's inequality
\[ |\innerproduct{U(x)}{y}|=|\innerproduct{\Phi_p(x)}{y}|\leq\normaq{\Phi_p(x)}\,\normap{y}=\normap{y}.\]
Since $\innerproduct{U(x)}{x}=\normap{x}^p=1$, it follows that $h_K(U(x))=1$, i.e. ${U(x)\in \partial K^{\circ}}$.

Assume now in addition that $x_j=0$ for some $1\leq j\leq m$. Then
\[ \normaq{\Phi_p(x)+te_j}^q=\sum_{i\neq j}|x_i|^{q(p-1)}+|t|^q=1+|t|^q.\]
For every $y\in K$, 
\[
\begin{aligned}
\innerproduct{U(x)+tw}{y}&=\innerproduct{\Phi_p(x)+te_j}{y}\\
&\leq \normaq{\Phi_p(x)+te_j}\,\normap{y}\\
&\leq (1+|t|^q)^{1/q}.
\end{aligned}
\]
Hence, passing to the maximum over $y\in K$:
\begin{equation}\label{supportUpperBound}
h_K(U(x)+tw)\leq (1+|t|^q)^{1/q},\quad (t\in\ar).
\end{equation}
On the other hand,
\begin{equation}\label{supportLowerBound}
\innerproduct{U(x)+tw}{x}=1+tx_j=1.
\end{equation}
Combining (\ref{supportUpperBound}) with (\ref{supportLowerBound}) one obtains
\begin{equation}\label{supportTwoSideEstimate}
1\leq h_K(U(x)+tw)\leq (1+|t|^q)^{1/q},\qquad (t\in\ar).
\end{equation}
Applying (\ref{supportTwoSideEstimate}) and using the elementary inequality $(1+s)^{1/q}\leq 1+s/q$ valid for all $s\geq 0$ and $q>1$, it follows at once that
\[ D_th_K(U(x);w)\leq 2((1+|t|^q)^{1/q}-1)\leq \frac{2|t|^q}{q}.\]
\end{proof}

Call a point $u\in\partial K^{\circ}$ $j$-\emph{special}, if there exists an $x\in \partial K$ such that $u=U(x)$ and $x_j=0$. The previous lemma
shows that if $u$ is $j$-special, then the second-order difference operator $D_th_K(u; P_Ee_j)$ is $O(|t|^q)$ as $t\to 0$.
\begin{lemma}
If $\dim E\geq 3$, then there exists an index $1\leq j\leq m$ and a rectifiable path $\gamma:[0,1]\to\partial K^{\circ}$, 
which connects two antipodal points and all  of its points are $j$-special.
\end{lemma}
\begin{proof}

Since $\dim E\geq 3$, there exists some $1\leq j\leq m$ such that $P_Ee_j\neq 0$. Consequently, $\dim (E\cap e_j^{\perp})\geq 2$.
Pick two orthonormal vectors $\alpha,\beta\in E\cap e_j^{\perp}$, and put
\[ \eta(s)=\alpha \cos \pi s+\beta \sin \pi s,\qquad (s\in[0,1]).\]
Clearly $|\eta(s)|=1$ for all $s$. Put 
\[ x(s)=\frac{\eta(s)}{\normap{\eta(s)}},\qquad \gamma(s)=U(x(s)).\]
Since $x(s)\in e_j^{\perp}$ for every $s\in [0,1]$, Lemma 2 shows that $\gamma(s)\in\partial K^{\circ}$ for every $s\in [0,1]$, and moreover, that
\[ 0\le D_t h_K(\gamma(s);P_Ee_j)\le\frac{2}{q}|t|^q,\qquad (t\in\ar,\ \ s\in [0,1]).
\]
It remains to show that $\gamma$ is rectifiable, i.e., all its components are continuous and of bounded variation. To this end, write $\gamma(s)$ explicitly as
\[ \gamma(s)=P_E\Big(\Phi_p(\frac{\eta(s)}{\normap{\eta(s)}})\Big)=\normap{\eta(s)}^{1-p}P_E(\Phi_p(\eta(s))).\]
An orthogonal projection of a rectifiable path is rectifiable. Hence it suffices to show that the path 
$\Phi_p(\frac{\eta(s)}{\normap{\eta(s)}})$ is rectifiable. Its $i$-th coordinate is:
\begin{equation}\label{coordinate}
\normap{\eta(s)}^{1-p}\sgn{\eta_i(s)}|\eta_i(s)|^{p-1}.
\end{equation}
Each coordinate $\eta_i(s)$ is a linear combination of $\cos$ and $\sin$ in the interval $[0,\pi]$,  so  it is continuously piecewise monotone.
The function 
\[ \tau\to\sgn{\tau}|\tau|^{p-1}\] is monotonically increasing. Therefore, the function 
\[ s\to \sgn{\eta_i(s)}|\eta_i(s)|^{p-1}\] is also continuously piecewise monotone,
hence has bounded variation. The function $\normap{\eta(s)}$ is Lipschitz, because
\[\begin{aligned}
|\normap{\eta(s)}-\normap{\eta(t)}|&\leq\normap{\eta(s)-\eta(t)}\\
&=\normap{(\cos(s\pi)-\cos(t\pi))\alpha+(\sin(s\pi)-\sin(t\pi))\beta}\\
&\leq |\cos(s\pi)-\cos(t\pi)|\normap{\alpha}+|\sin(s\pi)-\sin(t\pi)|\normap{\beta}\\
&\leq \pi(\normap{\alpha}+\normap{\beta})|s-t|.\\
\end{aligned}
\]
Moreover, $\normap{\eta(s)}\geq |\eta(s)|=1$, hence the function $\normap{\eta(s)}^{1-p}$ also satisfies a Lipschitz condition in $[0,1]$. The $i$-th coordinate
(\ref{coordinate}) is therefore a product of continuous functions of bounded variation in the interval $[0,1]$, hence $\gamma$ is rectifiable.

Finally, $\gamma$ is antipodal:
\[ \gamma(1)=\normap{\alpha}^{1-p}P_E(\Phi_p(-\alpha))=-\normap{\alpha}^{1-p}P_E(\Phi_p(\alpha)) = -\gamma(0). \]
\end{proof}
We are ready to answer  question (\ref{theQuestion}).
\begin{theorem}
Let $1\leq p<2$. If $E$ is a subspace of $\ell_p^m$, with $\dim E\geq 3$, then $E\cap B_p^m$ is not a zonoid.
\end{theorem}
\begin{proof}
If $p=1$, then $K$ is a section of the octahedron, hence a polytope, whose polar is a zonotope. 
It is well known that a zonotope whose dimension is at least three is not a polar of a zonotope (\cite{Bolker}, Theorem 6.13). Assume therefore that $1<p<2$.
The case $m=\dim E$ is well known. Assume $3\leq \dim E<m$.
Let $L>0$ be the length of the rectifiable path obtained in Lemma 3. Reparametrize this path by arclength, obtaining a path
$\gamma:[0,L]\to\partial K^{\circ}$. Then $\gamma$ is $1$-Lipschitz and antipodal. 
Since reparametrization preserves the image of the path, all points of \(\gamma\) remain \(j\)-special, and the uniform 
estimate of Lemma 2 continues to hold.
 If $K$ is a zonoid, Theorem 1 can be applied directly: integrating $D_th_K(\gamma(s);P_Ee_j)$ over $[0,L]$ yields, for every  $0<t\leq\frac{L}{2|P_Ee_j|}$,
 \[ t^2\frac{h_K(P_E(e_j))^2}{\mu(\mathbb{S}^E)}\leq \int_0^L D_th_K(\gamma(s);P_E(e_j))\,ds\leq \frac{2L}{q}|t|^q.\]
As $q>2$, this implies $h_K(P_E(e_j))=0$, but $j$ was chosen so that $P_Ee_j\neq 0$. Thus we arrive at a contradiction. Hence $B_p^m\cap E$ is not a zonoid.
\end{proof}

\end{document}